\PassOptionsToPackage{backref=page}{hyperref}
\documentclass[12pt,letterpaper,reqno]{amsart}

\usepackage[T1]{fontenc}
\usepackage[utf8]{inputenc}
\usepackage{lmodern}
\usepackage{amsmath,amssymb,amsthm,mathtools,mathrsfs}
\usepackage{aliascnt}
\usepackage{microtype,listings,xcolor}
\usepackage{enumitem}
\usepackage{booktabs}
\usepackage{needspace}
\usepackage{doi}
\usepackage{hyperref}
\usepackage{tikz}
\usetikzlibrary{positioning,arrows.meta}
\usepackage{bookmark}
\usepackage[capitalize,noabbrev]{cleveref}

\hypersetup{
  pdfstartview={FitH},
  colorlinks=true,
  linkcolor=blue!55!black,
  citecolor=green!35!black,
  urlcolor=blue!55!black
}
\renewcommand*{\backref}[1]{}
\renewcommand*{\backrefalt}[4]{%
  \ifcase #1
  \or
    \quad$\hookleftarrow$, cited on page~#2%
  \else
    \quad$\hookleftarrow$, cited on pages~#2%
  \fi
}

\newtheorem{theorem}{Theorem}[section]

\newaliascnt{lemma}{theorem}
\newtheorem{lemma}[lemma]{Lemma}
\aliascntresetthe{lemma}

\newaliascnt{proposition}{theorem}
\newtheorem{proposition}[proposition]{Proposition}
\aliascntresetthe{proposition}

\newaliascnt{corollary}{theorem}
\newtheorem{corollary}[corollary]{Corollary}
\aliascntresetthe{corollary}

\newaliascnt{conjecture}{theorem}
\newtheorem{conjecture}[conjecture]{Conjecture}
\aliascntresetthe{conjecture}

\newaliascnt{problem}{theorem}

\aliascntresetthe{problem}

\theoremstyle{definition}
\newaliascnt{definition}{theorem}

\aliascntresetthe{definition}

\newaliascnt{example}{theorem}

\aliascntresetthe{example}

\newaliascnt{remark}{theorem}
\newtheorem{remark}[remark]{Remark}
\aliascntresetthe{remark}

\crefname{theorem}{Theorem}{Theorems}
\Crefname{theorem}{Theorem}{Theorems}
\crefname{lemma}{Lemma}{Lemmas}
\Crefname{lemma}{Lemma}{Lemmas}
\crefname{proposition}{Proposition}{Propositions}
\Crefname{proposition}{Proposition}{Propositions}
\crefname{corollary}{Corollary}{Corollaries}
\Crefname{corollary}{Corollary}{Corollaries}
\crefname{conjecture}{Conjecture}{Conjectures}
\Crefname{conjecture}{Conjecture}{Conjectures}

\newcommand{\R}{\mathbb R}

\newcommand{\Sphere}{\mathbb S}
\newcommand{\ip}[2]{\langle #1,#2\rangle}
\newcommand{\norm}[1]{\lVert #1\rVert}
\newcommand{\spanof}{\operatorname{span}}
\newcommand{\indminus}{\operatorname{ind}_{-}}
\newcommand{\bform}{\mathfrak b}

\begin{document}
\title[The fourth consecutive Dirichlet eigenvalue ratio]{A sharp bound for the fourth consecutive Dirichlet eigenvalue ratio}

\author[J.~Shi]{Jiachen Shi}
\address{School of Science, China University of Mining and Technology-Beijing, Beijing 100083, P.~R.~China}
\email{anssjc@outlook.com}

\date{}
\begin{abstract}
We prove that for every bounded domain $\Omega\subset\mathbb R^N$,
$N\ge2$, the fourth consecutive Dirichlet eigenvalue ratio satisfies $\lambda_5(\Omega)/\lambda_4(\Omega)<C_N,
\ C_N=j_{N/2,1}^2/j_{N/2-1,1}^2$, 
with the optimal constant even when $\Omega$ is required to have
smooth boundary. For arbitrary bounded open sets, we establish
the corresponding non-strict inequality and characterize its
equality cases. The proof combines Sobolev localization,
the rigidity of the Payne--P\'olya--Weinberger inequality,
a ball--annulus estimate, and a topological degree obstruction
on the four-dimensional low spectral subspace.
\end{abstract}
\maketitle

\section{Introduction}

Let $D\subset\R^N$ be a nonempty bounded open set, where $N\ge2$.
We write $\lambda_1(D)\le\lambda_2(D)\le\cdots$ for the eigenvalues
of the Dirichlet Laplacian, counted with multiplicity. We use the
variational realization on $H_0^1(D)$, the closure of $C_c^\infty(D)$
in $H^1(D)$. Throughout, a domain is a nonempty connected open set.
For a bounded domain $\Omega$, the first eigenvalue is simple and its
eigenfunction can be chosen strictly positive in $\Omega$.
We write $B_R(y):=\{x\in\R^N:|x-y|<R\}$ and $B_R:=B_R(0)$.
Define $C_N:=j_{N/2,1}^2/j_{N/2-1,1}^2$,
where $j_{\nu,k}$ denotes the $k$th positive zero of the Bessel
function $J_\nu$ of the first kind. Thus
$C_N=\lambda_2(B)/\lambda_1(B)$ for every ball $B\subset\R^N$.

The study of universal bounds for consecutive Dirichlet eigenvalues
began with the work of Payne, P\'olya, and Weinberger in 1955
\cite{PPW1955} and 1956 \cite[equation~(4)]{PPW1956}. Their planar
estimate gives $\lambda_{m+1}/\lambda_m\le3$.
Thompson \cite[equation~(4)]{Thompson1969}
subsequently established the $N$-dimensional bound
$\lambda_2/\lambda_1\le1+4/N$ for the first two eigenvalues,
and noted that the method could be extended to higher eigenvalues. The conjectured replacement of $3$ by the disk value $C_2$ led to
the sharp first-ratio problem. Ashbaugh and Benguria announced its
solution in 1991 \cite[equation~(5)]{AB1991a} and proved the sharp inequality
in every dimension in 1992 \cite[Section~2, equation~(2.1)]{AB1992}:
\begin{equation}\label{eq:ppw}
 \frac{\lambda_2(D)}{\lambda_1(D)}\le C_N.
\end{equation}
The alternative proof in \cite[Theorem~2.5]{AB1992second} clarified the Bessel
monotonicity properties underlying the argument. Chiti's comparison
and reverse H\"older inequalities \cite{Chiti1982,Chiti1983} are
central to this development; a detailed account is given in
\cite[Sections~6.2--6.4]{BLL2012}. For arbitrary open sets, equality is
naturally expressed in terms of the Dirichlet form domain, rather
than literal equality of sets. We recall the precise connected
equality case in Section~\ref{sec:localization}; see also
\cite[Section~7.6.2, Remark~7.57]{BDP2017}.

For higher ratios, Ashbaugh and Benguria used nodal domains.
Their estimate for $\lambda_3/\lambda_2$
\cite[Theorem~3.1]{AB1991b} was followed by
\begin{equation}\label{eq:known}
 \frac{\lambda_4(\Omega)}{\lambda_2(\Omega)}<C_N
\end{equation}
for bounded domains \cite[Corollary~2.4]{AB1993}. They also obtained bounds for
other combinations of low eigenvalues \cite{AB1993more} and the
iterated estimate $\lambda_{2^r}/\lambda_1\le C_N^r$ for positive
integers $r$ \cite[equation~(3)]{AB1994}. A related line of work concerns
universal inequalities involving several preceding eigenvalues:
the Hile--Protter inequality \cite[p.~524]{HP1980} and Yang's inequalities
are surveyed in \cite[Sections~2--3]{Ashbaugh2002} and treated within a common
framework in \cite[Theorem~2.1]{AH2004}. Spherical harmonics also enter the
extensions of PPW inequalities in \cite{AH2008}.

The sharp consecutive-ratio question is explicitly recorded in
\cite[Section~4, equation~(4.2)]{Ashbaugh1999}, in
\cite[Section~1.1(1), p.~400]{MFO2009}, and in
\cite[Remark~1.4]{CZY2016}.

\begin{conjecture}\label{conj:consecutive}
For every bounded domain $\Omega\subset\R^N$ and every integer
$m\ge1$,
\[
 \frac{\lambda_{m+1}(\Omega)}{\lambda_m(\Omega)}\le C_N.
\]
\end{conjecture}

The case $m=1$ is \eqref{eq:ppw}, and the cases $m=2,3$ follow
from \eqref{eq:known}. The 2009 Oberwolfach problem list records
$m=4$ as the first unresolved index and also asks for strictness
on connected domains when $m>1$ \cite[p.~400]{MFO2009}.
The following theorem settles that index in every dimension.

\begin{theorem}\label{thm:main}
For every bounded domain $\Omega\subset\R^N$, $N\ge2$,
\[
 \frac{\lambda_5(\Omega)}{\lambda_4(\Omega)}<C_N.
\]
\end{theorem}

No boundary regularity is assumed. The constant is optimal even
among smooth bounded connected domains: four congruent balls
joined by tubes of vanishing width approach equality.
Corollaries~\ref{cor:equality} and~\ref{cor:sharpness} give the
disconnected equality cases and the sharpness statement.

\begin{remark}[Recent related work]\label{rem:related-work}
A recent, closely related preprint by Song and Zhang
\cite{SongZhang2026} establishes the non-strict estimate
\[
  \frac{\lambda_5(\Omega)}{\lambda_4(\Omega)}\le C_N
\]
for bounded domains in \cite[Theorem~1.2]{SongZhang2026}, and extends the
same estimate to arbitrary bounded open sets in \cite[Theorem~1.3]{SongZhang2026}. In contrast, Theorem~\ref{thm:main} establishes
the strict inequality for bounded domains, while
Corollary~\ref{cor:equality} treats arbitrary bounded open
sets, where the estimate is necessarily non-strict and the
equality cases are characterized. Although the main results of the two works are closely
related, our work was developed independently of
\cite{SongZhang2026}.\footnote{For reference,
version~1 of our Lean formalization was archived
on \href{https://palomar-registry.org/entry?id=PALOMAR-2026-10-22-000012\&version=1}{Palomar}
at \href{https://data.palomar-registry.org/evidence/PALOMAR-2026-10-22-000012-v1/bdd1f5ba1599a2548567f66242e286e3957e042cc96f87b2e72ba7d32dd90d47/source-archive.json}{06:12:54 UTC} on 22 October 2026, whereas version~1
of \cite{SongZhang2026} was submitted to arXiv at
10:57:56 UTC on the same day.}
\end{remark}

It is useful to distinguish Conjecture~\ref{conj:consecutive}
from the stronger proposed inequality $\lambda_{2m}/\lambda_m\le C_N$,
recorded in \cite[Problem~3]{AshbaughOpen1999} and discussed in
\cite[p.~1021]{MFO2007} and \cite[Section~1.1(2)]{MFO2009}.
He, Tang, and Zhang \cite[Theorem~1.2 and Lemma~2.2]{HTZ2026} give
smooth connected planar counterexamples to that stronger statement for
every $m\ge3$.
Their examples concern the index $2m$, not the consecutive index
$m+1$. Other related results concern reciprocal sums of gaps above
the first eigenvalue (see \cite[Theorem~1.1]{WX2021} and
\cite[Theorem~1.2]{LTZ2026}), and estimates for ratios of arbitrary
eigenvalues on convex domains \cite[Theorems~1.1--1.2]{Funano2026}.
These questions involve different spectral quantities or additional
geometric assumptions.

\subsection{Proof strategy}

The starting point is the nodal-domain method of Ashbaugh and
Benguria \cite[Section~2]{AB1993}. The first-ratio PPW inequality, its
Chiti-based equality analysis \cite[Section~2]{AB1992},
Sobolev localization on sign sets, and the min--max principle are
established ingredients. The localization facts fit the general
nodal-domain framework in \cite[Sections~3 and~4.2]{KS2020}. The
elementary geometry of a quadratic form of negative index one and the
degree theory used below are likewise classical; for the latter see
\cite[Section~2.2]{Hatcher2002}. Our contribution is their use on the entire
four-dimensional low spectral subspace, rather than on the nodal
domains of a single eigenfunction.

More precisely, balancing the shifted energies of the positive
and negative parts produces a set separating the ground state
from its negative on the unit sphere of that spectral subspace.
Under the contradictory eigenvalue-gap assumption,
the restriction of the shifted quadratic form to each
sign space has negative index two. Compactly supported local test
functions make this statement stable under perturbation without
requiring continuity of eigenfunctions on varying sign sets.
Taking the form-orthogonal complement of the positive part leaves
a form of negative index one. Its two negative cones define a
double cover on which local negative test functions can be joined
continuously. This construction does not require the varying
sign spaces to form a vector bundle.

The decisive step is to project this continuous choice back to
the low spectral subspace. The resulting vector can be made
perpendicular to both the current spectral vector and the ground
state, without vanishing. It therefore gives a nonvanishing
tangent vector along a map of nonzero degree to $\Sphere^2$.
The resulting homotopy to the antipodal composition contradicts
degree invariance. This balance--selection--projection argument is the
mechanism that reaches the fourth consecutive ratio.

Strictness also requires ruling out equality in the PPW comparison
on a sign set. For this purpose, the ball and its adjacent annulus
supply the auxiliary estimate in Lemma~\ref{lem:ball}, using the
full second ball eigenspace and the first spherical harmonics on
the annulus. This estimate strengthens the consequence at index
five needed for the main theorem. The mathematical argument is analytic
and does not rely on numerical computation; the separate Lean
formalization is described in Section~\ref{sec:lean}.

\begin{figure}[htbp]
\centering
\tikzset{
 node distance=6mm,
 every node/.style={font=\small,align=center},
 box/.style={
   draw,text width=57mm,minimum height=10mm,inner sep=3pt
 },
 >={Latex[length=2mm]}
}
\begin{tikzpicture}
\node[box] (a) {Four-dimensional spectral subspace};
\node[box,below=of a] (b)
  {Negative index two on each sign set};;
\node[box,below=of b] (c)
  {Double cover and degree obstruction};
\draw[->] (a)--(b);
\draw[->] (b)--(c);
\end{tikzpicture}
\caption{The argument for Theorem~\ref{thm:main}.}
\label{fig:proofs}
\end{figure}
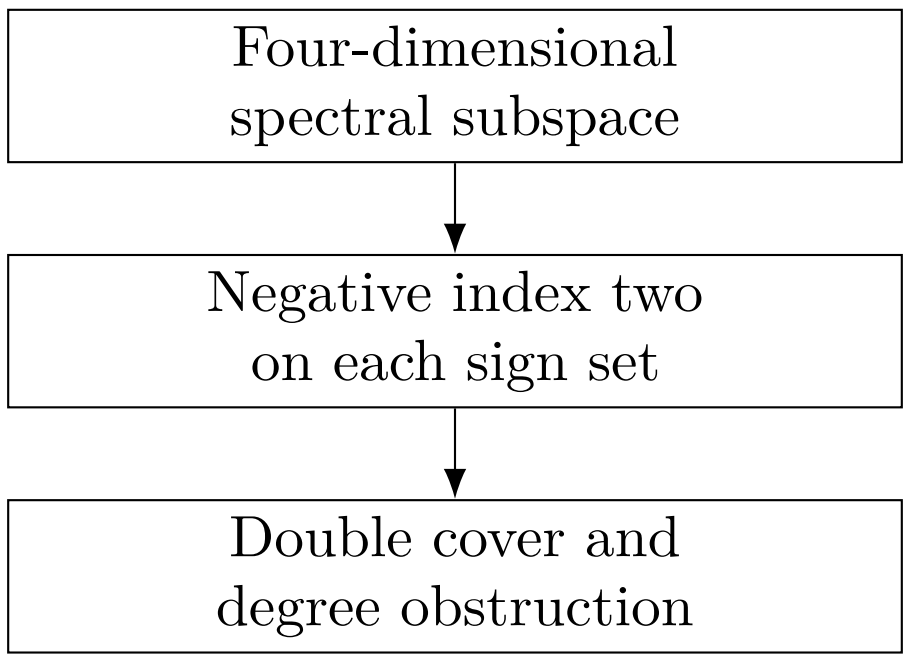

Figure~\ref{fig:proofs} summarizes the argument.

\subsection{Organization of the paper}

The paper is organized as follows. Section~\ref{sec:localization}
collects the spectral and Sobolev facts used in the proof. In addition
to standard localization and nodal-domain results, it contains the
ball--annulus estimate of Lemma~\ref{lem:ball}, which is the key
ingredient in the strictness argument.

Section~\ref{sec:topology} establishes two abstract lemmas: one
describing the negative cone of a continuous symmetric bilinear form
of negative index one, and the other giving a degree obstruction
for maps into $\Sphere^2$.

In Section~\ref{sec:fourth}, we prove Theorem~\ref{thm:main} by
contradiction, combining the analytic and topological ingredients
from the preceding sections.

Finally, Section~\ref{sec:sharpness} proves two corollaries.
The first extends the non-strict inequality to arbitrary bounded
open sets and characterizes its equality case, which necessarily
has at least four connected components. The second shows that
$C_N$ is sharp even among smooth bounded connected domains, by
joining four congruent balls with tubes whose widths tend to zero.

\subsection*{Lean formalization}\label{sec:lean}

Theorem~\ref{thm:main} has been formalized in Lean~4. The formalization
was registered as version~1 of Palomar entry
\href{https://palomar-registry.org/entry?id=PALOMAR-2026-10-22-000012\&version=1}
{\texttt{PALOMAR-2026-10-22-000012}}, and the registry reports that
mechanical verification passed.

\subsection*{Statement on AI usage}

\href{https://github.com/RGConj/fourth-dirichlet-eigenvalue-ratio-ai-draft}{The original mathematical proof} was developed with the assistance of ChatGPT, which is still available for transparency's sake. The author has fully understood the proof and rewritten it. 
The Lean formalization was completed with the assistance of Aristotle and Codex.
The author is responsible for the mathematical statements and for the final
content of the manuscript.

\section{Spectral preliminaries and localization}\label{sec:localization}

All function spaces in the proof are real. Sobolev
functions are identified up to equality almost everywhere.
Equalities and pointwise inequalities involving Sobolev
functions or their weak gradients are understood almost
everywhere unless stated otherwise. When defining sign
sets or nodal domains of Dirichlet eigenfunctions, we
always use their smooth interior representatives.
Functions in $H_0^1(D)$ are identified with their zero
extensions to $H^1(\R^N)$; comparisons of form domains
always use this identification.
 For a bounded open set $D\subset\mathbb R^N$ and
$v,w\in H_0^1(D)$, we write
\[
q_D(v,w)=\int_D\nabla v\cdot\nabla w,
\qquad
\langle v,w\rangle_D=\int_Dvw,
\]
and
\[
\|v\|_{2,D}^2=\langle v,v\rangle_D,
\qquad
\mathcal R_D(v)=
\frac{q_D(v,v)}{\|v\|_{2,D}^2}
\,,\,v\neq 0.
\]
When $D=\Omega$, we omit the subscript and write
$q$, $\langle\cdot,\cdot\rangle$, $\|\cdot\|_2$,
and $\mathcal R$, respectively.
We write $q[v]=q(v,v)$ and use subscripts on $q$ and $\mathcal R$
when the underlying open set needs to be specified. The notation
$\bform[v]$ similarly means $\bform(v,v)$ for a symmetric bilinear
form. We use standard Sobolev chain rules, truncation, compactness,
and variational spectral theory; see
\cite[Section~5.10, Problems~17--18, and Sections~5.7 and~6.5.1]{Evans2010}.

We first record the rigidity in the equality case of the PPW inequality
for connected open sets. This characterization will be used below to
turn a possible equality in a sign-set comparison into an explicit
ball model.
\begin{proposition}\label{prop:ppw-equality}
If a bounded connected open set $D$ satisfies
$\lambda_2(D)=C_N\lambda_1(D)$, then there is a ball $B$ such that
the positive normalized first eigenfunctions of $D$ and $B$ agree
almost everywhere after zero extension to $\R^N$.
\end{proposition}

\begin{proof}
Let $f$ be the zero-extended positive ground state of $D$, and let
$f^*$ be its spherically symmetric decreasing rearrangement. The
classical PPW proof \cite[Section~2]{AB1992}, in the form presented
in \cite[Section~6.2]{BLL2012}, gives, after a translation,
\begin{equation}\label{eq:ppw-chain}
\begin{aligned}
 \lambda_2(D)-\lambda_1(D)
 &\le\frac{\int_{\R^N}\omega(|x|)f(x)^2\,dx}
               {\int_{\R^N}g(|x|)^2f(x)^2\,dx}\\
 &\le\frac{\int_{\R^N}\omega(|x|)(f^*)^2\,dx}
               {\int_{\R^N}g(|x|)^2(f^*)^2\,dx}\\
 &\le\frac{\int_{\R^N}\omega(|x|)z^2\,dx}
               {\int_{\R^N}g(|x|)^2z^2\,dx}
 =(C_N-1)\lambda_1(D).
\end{aligned}
\end{equation}
Here $z$ is the ground state of the comparison ball
$B_R$, chosen so that
$\lambda_1(B_R)=\lambda_1(D)$.
The standard PPW weight $g$ is the quotient of the
degree-one and degree-zero radial ball factors on
$(0,R)$, extended constantly to $[R,\infty)$.
Set
\[
\omega(r)=g'(r)^2+(N-1)\frac{g(r)^2}{r^2}.
\]
The function $g$ is nondecreasing, whereas $\omega$
is strictly decreasing for $r>0$; see
\cite[Theorem~2.5]{AB1992second} and
\cite[Sections~6.2--6.3]{BLL2012}.

The hypothesis forces equality throughout \eqref{eq:ppw-chain}.
Equality in the second inequality gives $f=f^*$ almost everywhere.
By Chiti's comparison theorem
\cite[Lemma~6.2 and Section~6.4]{BLL2012}, also
\cite[Section~4, equation~(32)]{Chiti1982} and
\cite[equation~(19)]{Chiti1983}, normalize $z$ and $f^*$ to have unit
$L^2(\R^N)$ norm. There is a radius $r_0$ such that
\[
 \begin{cases}
 z^2-(f^*)^2\ge0,&r<r_0,\\
 z^2-(f^*)^2\le0,&r>r_0,
 \end{cases}
 \qquad
 \int_{\R^N}\bigl(z^2-(f^*)^2\bigr)\,dx=0.
\]
Equality in the third inequality implies
\[
 \int_{\R^N}\bigl(\omega(|x|)-\omega(r_0)\bigr)
                    \bigl(z^2-(f^*)^2\bigr)\,dx
 =\int_{\R^N}\omega(|x|)
                    \bigl(z^2-(f^*)^2\bigr)\,dx=0.
\]

The integrand on the left-hand side is nonnegative.
Since $\omega$ is strictly decreasing, it can vanish
almost everywhere only if
$z^2=(f^*)^2$ almost everywhere.
 Since $z$ and $f^*$ are nonnegative,
$z=f^*$ almost everywhere, and therefore $z=f$ almost everywhere.
\end{proof}

We begin with a localization fact for Sobolev functions. It ensures
that the positive and negative parts of a continuous $H_0^1$ function
belong to the Dirichlet spaces of their respective sign sets, and that
the two parts are orthogonal for both the Dirichlet form and the
$L^2$ inner product.
\begin{lemma}\label{lem:parts}
Let $\Omega\subset\R^N$ be a bounded domain, $N\ge2$, and let
$v\in H_0^1(\Omega)\cap C(\Omega)$. Set
\[
 v^+=\max\{v,0\},\qquad v^-=\max\{-v,0\},\qquad
 D_\pm(v)=\{x\in\Omega:v^\pm(x)>0\}.
\]
Then $v^\pm\in H_0^1(D_\pm(v))$, and $v^+,v^-$ are orthogonal
both for $q$ and for the $L^2$ inner product.
\end{lemma}

\begin{proof}
For the first assertion it is enough to prove the following more
general fact: if $f\in H_0^1(\Omega)\cap C(\Omega)$ is nonnegative
and $D=\{x\in\Omega:f(x)>0\}$, then $f\in H_0^1(D)$.
Choose $f_k\in C_c^\infty(\Omega)$ with $f_k\to f$ in $H^1(\Omega)$.
For $\varepsilon>0$, define $ w_{k,\varepsilon}=\min\{(f-\varepsilon)_+,(f_k)_+\}.$ 
This belongs to $H^1(\Omega)$, and $ \operatorname{supp}w_{k,\varepsilon}
 \subset\operatorname{supp}f_k\cap\{x\in\Omega:f(x)\ge\varepsilon\}.$ 
By continuity of $f$, the set on the right is a compact subset of
$D$. Thus $w_{k,\varepsilon}\in H_0^1(D)$.

For fixed $\varepsilon$, continuity of truncation in $H^1$ gives
$(f_k)_+\to f$ in $H^1(\Omega)$ and hence
$w_{k,\varepsilon}\to(f-\varepsilon)_+$ in $H^1(\Omega)$.
Since $H_0^1(D)$ is closed, $(f-\varepsilon)_+\in H_0^1(D)$.

Finally, $0\le(f-\varepsilon)_+\le f$, and dominated convergence
gives convergence to $f$ in $L^2(\Omega)$ as $\varepsilon\downarrow0$.
The Sobolev chain rule gives $ \nabla(f-\varepsilon)_+
 =\mathbf1_{\{f>\varepsilon\}}\nabla f
 \longrightarrow\mathbf1_{\{f>0\}}\nabla f.$ 
Since $\nabla f=0$ almost everywhere on $\{f=0\}$, the limit is
$\nabla f$ almost everywhere. Moreover,
$|\nabla(f-\varepsilon)_+-\nabla f|^2\le|\nabla f|^2$.
Dominated convergence therefore gives convergence in $H^1(\Omega)$.
Closedness of $H_0^1(D)$ proves the claim, which applies to $v^\pm$.

The sign sets are disjoint, so $v^+v^-=0$ and
$\int_\Omega v^+v^-=0$. Approximation by compactly supported smooth
functions on the respective sign sets shows that their gradients
also have disjoint supports almost everywhere. Consequently
$\int_\Omega\nabla v^+\cdot\nabla v^-=0$.
\end{proof}

The localization result above permits us to treat the restriction of
an eigenfunction to an individual nodal domain as an admissible
Dirichlet function. The next proposition shows that, on each connected
nodal domain, this restriction, after a possible change of sign, is
necessarily a first eigenfunction.
\begin{proposition}\label{prop:nodal}
Let $u\in H_0^1(\Omega)$ be a Dirichlet eigenfunction with eigenvalue
$\lambda$, and let $D$ be a connected component of $\{u\ne0\}$.
After a possible change of sign, $u|_D$ is a positive first Dirichlet
eigenfunction on $D$, and $\lambda_1(D)=\lambda$.
\end{proposition}

\begin{proof}
Interior elliptic regularity gives a continuous representative of
$u$. Since $D$ is connected and $u|_D$ never vanishes, this restriction
has a constant sign. Change the sign so that $u|_D>0$. Then $D$ is a
connected component of $\{u>0\}$, both open and closed relative to
that set, and is open in $\R^N$. By Lemma~\ref{lem:parts},
$u^+\in H_0^1(\{u>0\})$. Restricting compactly supported smooth
approximations to $D$ yields $u|_D\in H_0^1(D)$.

For $\eta\in C_c^\infty(D)$, its zero extension is in
$C_c^\infty(\Omega)$. The weak eigenvalue equation therefore gives $ \int_D\nabla(u|_D)\cdot\nabla\eta
 =\lambda\int_D(u|_D)\eta.$ 
By density this holds for every $\eta\in H_0^1(D)$. Thus $u|_D$ is
a weak eigenfunction on $D$ with eigenvalue $\lambda$, and
$\lambda_1(D)\le\mathcal R_D(u|_D)=\lambda$.
If the inequality were strict, $u|_D$ would be orthogonal to the
positive first eigenfunction $\phi_1$ of $D$. But
$\int_D(u|_D)\phi_1>0$, a contradiction. Hence $\lambda_1(D)=\lambda$.
See also \cite[Section~4.2, Theorem~4.19]{KS2020} for the broader
nodal-domain framework.
\end{proof}

\begin{lemma}\label{lem:full-measure}
Let $G\subset\R^N$ be open, let $U\subset\R^N$ be a domain, and
let $u\in H_0^1(G)$, with zero extension $\widetilde u$.
Suppose a nowhere vanishing function $\Phi\in C^\infty(U)$ satisfies
$u=\Phi$ almost everywhere on $G\cap U$. Then either $|G\cap U|=0$ or $|U\setminus G|=0$.
\end{lemma}

\begin{proof}

On $U$, define $h=\widetilde u/\Phi$. Then
\[
h(x)=
\begin{cases}
1,&x\in U\cap G,\\
0,&x\in U\setminus G,
\end{cases}
\quad\text{for almost every }x\in U.
\]
In particular, $h^2=h$ almost everywhere in $U$.
Since $1/\Phi\in C^\infty(U)$, we have
$h\in H^1_{\rm loc}(U)$. The Sobolev chain rule gives $\nabla h=\nabla(h^2)=2h\nabla h$ 
 almost everywhere in $U$. 
Thus $(2h-1)\nabla h=0$ almost everywhere.
As $|2h-1|=1$ almost everywhere, 
$\nabla h=0$ almost everywhere. The Poincar\'e inequality and
connectedness of $U$ imply that $h$ is constant almost everywhere
on $U$. The two possible constants give the two alternatives.
\end{proof}

The ball--annulus comparison below requires a quantitative lower bound
for the second eigenvalue of a ball. We record the strict estimate
that separates the second eigenvalue from the first by more than
$(N-1)/R^2$.
\begin{lemma}\label{lem:ball-gap}
For a ball $B_R\subset\R^N$, $N\ge2$,
\[
 \lambda_2(B_R)>\lambda_1(B_R)+\frac{N-1}{R^2}.
\]
\end{lemma}

\begin{proof}
By the spectral structure of the ball
\cite[Section~1.2.3, Theorem~1.2.16 and Exercise~1.2.21]{LMP2023},
we may take a second eigenfunction of the form $f(r)\theta_1$, where
\[
 f(r)=cr^{1-N/2}J_{N/2}\left(\frac{j_{N/2,1}}Rr\right),\qquad
 \theta_1(x)=\frac{x_1}{|x|},\qquad
 -\Delta_{\Sphere^{N-1}}\theta_1=(N-1)\theta_1.
\]
Consequently,
\begin{align*}
 \lambda_2(B_R)
 &=\frac{\int_{B_R}\bigl((f')^2\theta_1^2+
         f^2|x|^{-2}|\nabla_{\Sphere^{N-1}}\theta_1|^2\bigr)\,dx}
        {\int_{B_R}f^2\theta_1^2\,dx}\\
 &=\frac{\int_0^R\bigl((f')^2+(N-1)r^{-2}f^2\bigr)r^{N-1}\,dr}
        {\int_0^Rf^2r^{N-1}\,dr}
 >\lambda_1(B_R)+\frac{N-1}{R^2}.
\end{align*}
Indeed, $x\mapsto f(|x|)$ belongs to $H_0^1(B_R)$,
so its radial Rayleigh quotient is at least
$\lambda_1(B_R)$. Moreover,
$r^{-2}>R^{-2}$ for $0<r<R$ and $f\not\equiv0$,
which makes the angular contribution strictly
larger than $(N-1)/R^2$.
\end{proof}

We next establish the auxiliary estimate that supplies strictness in
the equality case of PPW. If a nodal-domain eigenfunction coincides,
after zero extension, with the ground state of a ball, the adjacent
annulus provides a further family of low-Rayleigh-quotient test
functions. Combining the ball and annulus test spaces yields a strict
upper bound for $\lambda_{2N+2}(\Omega)$.
\begin{lemma}\label{lem:ball}
Let $\Omega\subset\R^N$ be a bounded domain, $N\ge2$, and let $u$
be a sign-changing Dirichlet eigenfunction with eigenvalue $a$.
Suppose that on one nodal domain $D$, the zero extension of $u|_D$
is proportional to the zero-extended ground state of the ball
\[
 B=B_R(0),\qquad R=\frac{j_{\nu,1}}{\sqrt a},\qquad \nu=\frac N2-1.
\]
Then $\lambda_{2N+2}(\Omega)<C_Na$.
\end{lemma}

\begin{proof}
Replacing $u$ by $-u$ if necessary, we may assume
that $u>0$ on $D$. 
Set
\[
 R'=\frac{j_{\nu,2}}{\sqrt a},\qquad
 A=\{x\in\R^N:R<|x|<R'\}.
\]
The ball spectrum and the dimensions of spherical harmonic spaces
\cite[Section~1.2.3, Theorem~1.2.16 and Exercise~1.2.21]{LMP2023},
together with Bessel-zero interlacing \cite[equation~(10.21.2)]{DLMF},
give
\[
 \lambda_1(B)=\frac{j_{\nu,1}^2}{R^2}=a,\qquad
 \lambda_2(B)=\frac{j_{\nu+1,1}^2}{R^2}=C_Na,
\]
with multiplicities $1$ and $N$, respectively.
By hypothesis there is a constant $c>0$ such that
\[
 \Phi(x)=c|x|^{-\nu}J_\nu(\sqrt a\,|x|)
\]
agrees almost everywhere with $u$ on $D$. The Bessel power series
\cite[Equation~10.2.2]{DLMF} extends $\Phi$ across the origin to a
real analytic function on $\R^N$, satisfying $-\Delta\Phi=a\Phi$
on $\mathbb{R}^N$. By interior analytic regularity
\cite[Theorem~2.2.1(ii)]{LMP2023} (see also \cite{MN1957}),
$u$ has a real analytic representative on $\Omega$, with $-\Delta u=au$.
Since $\Omega$ is connected and the analytic representatives of $u$ and
$\Phi$ agree on D, we have $u=\Phi$
throughout $\Omega$.

The ball ground state is strictly positive inside $B$ and its zero
extension vanishes almost everywhere outside $B$. Since $u>0$ on
$D$, it follows that $D\subset B$. Choose $x_+\in D$, so
$|x_+|<R$ and $u(x_+)>0$, and choose $x_-\in\Omega$ with
$u(x_-)<0$. Necessarily $|x_-|>R$. A path from $x_+$ to $x_-$
in $\Omega$ shows that $A\cap\Omega$ is nonempty and open, hence
$|A\cap\Omega|>0$.

Because $u\in H_0^1(\Omega)$ and $\Phi$ never vanishes on $A$,
Lemma~\ref{lem:full-measure} implies $|A\setminus\Omega|=0$.
Thus $\widetilde u=\Phi$ almost everywhere on $A$. Take any
$\eta\in C_c^\infty(A)$ and define
\[
 \chi(x)=\begin{cases}\eta(x)/\Phi(x),&x\in A,\\0,&x\notin A.\end{cases}
\]
Then $\chi\in C_c^\infty(\R^N)$ and
$\chi\widetilde u=\eta$ almost everywhere in $\R^N$, so $\eta\in H_0^1(\Omega)$.
Hence $C_c^\infty(A)\subset H_0^1(\Omega)$; taking the
$H^1(\Omega)$ closure gives $H_0^1(A)\subset H_0^1(\Omega)$.

By the initial hypothesis $\widetilde{u|_D}=c\widetilde z_B$ and
Lemma~\ref{lem:parts}, this zero extension belongs to $H_0^1(\Omega)$.
For $\eta\in C_c^\infty(B)$, use $\chi'=\eta/(cz_B)$ and the same
argument to obtain $H_0^1(B)\subset H_0^1(\Omega)$.

Put $\psi=-\Phi|_A$. The function $\Phi$ is negative inside $A$
and zero on its boundary, so $\psi>0$ in $A$, vanishes on its
boundary, and satisfies $-\Delta\psi=a\psi$. Thus $\psi$ is a first
eigenfunction of $A$, with $\lambda_1(A)=a$. For $x\ne0$, set
\[
 \theta_i(x)=\frac{x_i}{|x|}\quad(1\le i\le N),\qquad
 V_A=\spanof\{\psi,\psi\theta_1,\ldots,\psi\theta_N\}.
\]
By the orthogonality of spherical harmonics, these
functions are pairwise orthogonal with respect to both
the $L^2(A)$ inner product and the Dirichlet form $q_A$.
In particular, $\dim V_A=N+1$. We have $\mathcal R_A(\psi)=a$, and
\begin{align*}
 \mathcal R_A(\psi\theta_i)
 &=\frac{\norm{\nabla(\psi\theta_i)}_{2,A}^2}{\norm{\psi\theta_i}_{2,A}^2}\\
 &=\frac{\int_A\bigl((\psi')^2\theta_i^2+
           \psi^2r^{-2}|\nabla_{\Sphere^{N-1}}\theta_i|^2\bigr)\,dx}
         {\int_A\psi^2\theta_i^2\,dx}\\
 &=a+(N-1)\frac{\int_R^{R'}\psi^2r^{N-3}\,dr}
                    {\int_R^{R'}\psi^2r^{N-1}\,dr}
 <a+\frac{N-1}{R^2}.
\end{align*}
By Lemma~\ref{lem:ball-gap},
$\mathcal R_A(\psi\theta_i)<a+(N-1)/R^2<\lambda_2(B)=C_Na$.

Using the first $N+1$ ball eigenfunctions, choose $V_B$ with
\[
 \dim V_B=N+1,\qquad
 \sup_{0\ne v\in V_B}\mathcal R_B(v)=C_Na.
\]
Since $A$ and $B$ are disjoint, the zero-extended functions in
$V_A$ and $V_B$, as well as their gradients, have almost disjoint supports.
Let $V=V_A\oplus V_B$, so $\dim V=2N+2$. Every nonzero $v\in V$
satisfies $\mathcal R_\Omega(v)\le C_Na$, and equality forces
$v\in V_B$.

Suppose now, for a contradiction, that $ \lambda_{2N+2}(\Omega)\ge C_Na.$ 
Let $e_1,\ldots,e_{2N+1}$ be the first $2N+1$ orthonormal
eigenfunctions of $\Omega$. The linear map
\[
 V\longrightarrow\R^{2N+1},\qquad
 v\longmapsto(\ip v{e_1},\ldots,\ip v{e_{2N+1}})
\]
has a nonzero kernel vector $v_0$. By min--max, $ \mathcal R_\Omega(v_0)\ge\lambda_{2N+2}(\Omega)\ge C_Na.$ 
Therefore $\mathcal R_\Omega(v_0)=C_Na$, so $v_0\in V_B$ and
$v_0$ vanishes on $A$. Equality in min--max makes $v_0|_\Omega$
an eigenfunction with eigenvalue $C_Na$. It vanishes on the nonempty
open set $A\cap\Omega$, and hence vanishes identically by interior
analyticity and connectedness, a contradiction. This proves
$\lambda_{2N+2}(\Omega)<C_Na$.
\end{proof}

\begin{lemma}\label{lem:four-second}
For every bounded domain $\Omega\subset\R^N$, $N\ge2$,
\[
 \lambda_4(\Omega)<C_N\lambda_2(\Omega).
\]
\end{lemma}

\begin{proof}
Take a second eigenfunction $u$ of $\Omega$; it changes sign.
Lemma~\ref{lem:parts} gives $u^\pm\in H_0^1(D_\pm(u))$, and
$\mathcal R(u^\pm)=\lambda_2(\Omega)$. Proposition~\ref{prop:nodal}
shows that every nodal domain has first eigenvalue
$\lambda_2(\Omega)$, so $\lambda_1(D_\pm(u))=\lambda_2(\Omega)$.
Applying PPW to a connected component of each sign set, and using
domain monotonicity, yields
$\lambda_2(D_\pm(u))\le C_N\lambda_2(\Omega)$.
If both inequalities are strict, disjointness of the sign sets and
min--max give $\lambda_4(\Omega)<C_N\lambda_2(\Omega)$.

Otherwise, suppose $\lambda_2(D_+(u))=C_N\lambda_2(\Omega)$.
Then the first eigenvalue of $D_+(u)$ is simple. Each connected
component contributes at least one copy of
$\lambda_1(D_+(u))$, so $D_+(u)$ is connected. Equality in PPW,
Proposition~\ref{prop:ppw-equality}, and Lemma~\ref{lem:ball} give
\[
 \lambda_4(\Omega)\le\lambda_{2N+2}(\Omega)<C_N\lambda_2(\Omega).
\]
This is the nodal-domain estimate of \cite[Corollary~2.4]{AB1993}, with the
strictness argument written in the order of the present proof.
\end{proof}

\begin{lemma}\label{lem:form-ball}
Let $D\subset\R^N$ be bounded connected and open, with positive first
Dirichlet eigenfunction $z_D$, and let $z_B$ be the positive first
Dirichlet eigenfunction of a ball $B$. If their zero extensions
agree almost everywhere on $\R^N$, then
\[
H_0^1(B)=H_0^1(D).
\]
\end{lemma}

\begin{proof}
If $D$ contained a point of $\R^N\setminus\overline B$, then
$D\setminus\overline B$ would be a nonempty open set. 
On this nonempty open set,
$\widetilde z_D>0$ almost everywhere, whereas
$\widetilde z_B=0$ almost everywhere,
contradicting the assumed equality of their
zero extensions.

Thus $D\subset\overline B$. Since $D$ is open, $D\subset B$, and
$H_0^1(D)\subset H_0^1(B)$.

For $\eta\in C_c^\infty(B)$ define
\[
 m(x)=\begin{cases}\eta(x)/z_B(x),&x\in B,\\0,&x\notin B.\end{cases}
\]
The ground state is smooth and positive in $B$, and
$\operatorname{supp}m\subset\operatorname{supp}\eta$, so
$m\in C_c^\infty(\R^N)$. Since $z_D\in H_0^1(D)$,
$mz_D\in H_0^1(D)$, and the zero extension
of $mz_D$ agrees almost everywhere with
$\eta$ on $\R^N$. Hence
$\eta\in H_0^1(D)$.
Taking closures proves $H_0^1(B)\subset H_0^1(D)$.
\end{proof}

\section{Negative cones and a degree obstruction}\label{sec:topology}

We now turn to the geometry of symmetric bilinear forms, which will be used in the next section. The negative index of a symmetric bilinear form is the largest
possible dimension of a linear subspace on which the form is
strictly negative on every nonzero vector. We denote it by
$\indminus(\bform)$. The
negative-index-one condition forces the negative cone to have exactly
two convex components; moreover, the sign of the bilinear pairing
determines whether two negative vectors lie in the same component.
This structure will be used to make a continuous choice of negative
directions.
\begin{lemma}\label{lem:cone}
Let $\bform$ be a continuous symmetric bilinear form of negative
index one on a real normed vector space $V$. Then
\[
 \mathcal C=\{v\in V:\bform[v]<0\}
\]
has exactly two convex connected components. For negative vectors
$v,w$, one has $\bform(v,w)\ne0$, and they belong to the same
component if and only if $\bform(v,w)<0$.
\end{lemma}

\begin{proof}
Choose $e\in V$ with $\bform[e]<0$ and let $W$ be its
$\bform$-orthogonal complement. Negative index one implies
$\bform[w]\ge0$ for all $w\in W$. Thus the Cauchy--Schwarz
inequality on $W$ reads $|\bform(x,y)|\le\sqrt{\bform[x]\bform[y]}\quad(x,y\in W).$ 
For $v\in V$, define
\[
 \alpha_v=\frac{\bform(v,e)}{\bform(e,e)},\qquad
 v_0=v-\alpha_ve.
\]
Then $\bform(v_0,e)=0$. If $v$ is negative, $\bform[v]=\bform[v_0]+\alpha_v^2\bform[e]<0, $ 
so $\alpha_v\ne0$ and $\bform[v_0]<-\alpha_v^2\bform[e]$. 
For two negative vectors $v,w$, $|\bform(v_0,w_0)|\le\sqrt{\bform[v_0]\bform[w_0]}
 <-|\alpha_v\alpha_w|\bform[e].$ 
Since $\bform(v,w)=\alpha_v\alpha_w\bform[e]+\bform(v_0,w_0)$,
we obtain $\bform(v,w)<0$ if $\alpha_v\alpha_w>0$, and
$\bform(v,w)>0$ if $\alpha_v\alpha_w<0$.

Set $\mathcal C_\pm=\{v\in\mathcal C:\pm\alpha_v>0\}$.
These are nonempty because $\alpha_e=1$ and $\alpha_{-e}=-1$.
For $v,w\in\mathcal C_+$, $t\in[0,1]$, and $z=tv+(1-t)w$,
linearity gives
\[
 \alpha_z=t\alpha_v+(1-t)\alpha_w>0,
\]
and
\[
 \bform[z]=t^2\bform[v]+(1-t)^2\bform[w]
               +2t(1-t)\bform(v,w)<0.
\]
Thus $z\in\mathcal C_+$. The same argument applies to
$\mathcal C_-$. They are therefore convex and connected.
The continuous map $v\mapsto\alpha_v$ takes them into different
components of $\R\setminus\{0\}$, so they are precisely the two
connected components of $\mathcal C$. The sign criterion follows.
\end{proof}

The degree argument will use the following obstruction: a map from a
compact oriented surface to $\Sphere^2$ cannot have nonzero degree if
there is a continuous, nowhere-vanishing vector field along the map
that is everywhere orthogonal to it. The lemma makes this precise,
including the case in which the surface is disconnected.
\begin{lemma}\label{lem:degree-zero}
Let $X$ be a compact oriented smooth surface without boundary, possibly
disconnected, and let $f:X\to\Sphere^2$ and $T:X\to\R^3$ be
continuous. If $T(x)\ne0$ and $\ip{T(x)}{f(x)}_{\mathbb{R}^3}=0$ for all $x$,
then $\deg f=0$, where the degree is summed over the components.
\end{lemma}

\begin{proof}
Normalize $T$ to have unit length and define
\[
 H(x,t)=\cos(\pi t)f(x)+\sin(\pi t)T(x),\qquad 0\le t\le1.
\]
Orthogonality makes $H$ a continuous map into $\Sphere^2$, with
$H(x,0)=f(x)$ and $H(x,1)=-f(x)$. Thus $f$ is homotopic to $-f$.
The antipodal map $A:\Sphere^2\to\Sphere^2$ has degree $-1$
\cite[Section~2.2, p.~134]{Hatcher2002}.
Since $X$ is compact, it has finitely many connected components
$X_1,\ldots,X_k$. Set $f_i=f|_{X_i}$.
For each $i$, homotopy invariance and multiplicativity of degree
\cite[Proposition~17.36, p.~459]{Lee2012} give $\deg f_i=\deg(A\circ f_i)=\deg(A)\deg f_i=-\deg f_i$. 
Hence $\deg f_i=0$ for every $i$, and therefore $\deg f=\sum_{i=1}^k\deg f_i=0.$.
\end{proof}

\section{Proof of the main theorem}\label{sec:fourth}

Assume, for a contradiction, that a bounded domain
$\Omega\subset\R^N$, $N\ge2$, satisfies
\begin{equation}\label{eq:contradiction-assumption}
 \lambda_5(\Omega)\ge C_N\lambda_4(\Omega).
\end{equation}
Throughout this section, we work under
assumption~\eqref{eq:contradiction-assumption}.
Define
\[
 Q(v)=q[v]-\lambda_4(\Omega)\norm v_2^2,\qquad
 \bform(v,w)=q(v,w)-\lambda_5(\Omega)\ip vw.
\]
Let $e_1,\ldots,e_4$ be the first four orthonormal eigenfunctions,
with $e_1>0$, and put
\[
 S=\spanof\{e_1,\ldots,e_4\},\qquad
 \mathcal S(S)=\{u\in S:\norm u_2=1\}\cong\Sphere^3.
\]
On this sphere define the odd function and its zero set
\[
 F(u)=Q(u^+)-Q(u^-),\qquad K=F^{-1}(0).
\]
Continuity of truncation in $H^1$ makes $F$ continuous. Since
$F(e_1)=\lambda_1(\Omega)-\lambda_4(\Omega)<0<F(-e_1)$,
$K$ is a nonempty compact set.

\begin{lemma}\label{lem:strict}
For every $u\in K$,
\[
 \lambda_2(D_+(u))<\lambda_5(\Omega),\qquad
 \lambda_2(D_-(u))<\lambda_5(\Omega).
\]
\end{lemma}

\begin{proof}
The spectral decomposition gives $\indminus(\bform)=4$;
$\bform$ is negative definite on $S$ and nonnegative on
$S^\perp\cap H_0^1(\Omega)$. For $u\in K$, $Q(u^+)=Q(u^-)=\tfrac12Q(u)\le0$. 
If $u^+\equiv0$, then $Q(u)=2Q(u^+)=0$. Since $u\in S$, it is
an eigenfunction with eigenvalue $\lambda_4(\Omega)$. Connectedness
gives $\lambda_1(\Omega)<\lambda_2(\Omega)\le\lambda_4(\Omega)$,
so $\ip u{e_1}=0$. On the other hand, $e_1>0$ and $u\le0$,
$u\not\equiv0$, imply $\ip u{e_1}<0$, a contradiction. Thus
$u^+\not\equiv0$, and likewise $u^-\not\equiv0$.
The bounds on $Q(u^\pm)$ therefore give
$\mathcal R(u^\pm)\le\lambda_4(\Omega)$.

By Lemma~\ref{lem:parts} and min--max,
$\lambda_1(D_\pm(u))\le\mathcal R(u^\pm)$. PPW applies directly
if the sign set is connected. Otherwise its first eigenvalue is
attained by a connected component $D_0$, and
\[
 \lambda_2(D_\pm(u))\le\lambda_2(D_0)
 \le C_N\lambda_1(D_0)=C_N\lambda_1(D_\pm(u)).
\]
In either case,
\begin{equation}\label{eq:sign-ppw}
 \lambda_2(D_\pm(u))
 \le C_N\lambda_1(D_\pm(u))
 \le C_N\mathcal R(u^\pm)
 \le C_N\lambda_4(\Omega)\le\lambda_5(\Omega).
\end{equation}

We now show that equality cannot hold
in~\eqref{eq:sign-ppw}.
 Suppose $\lambda_2(D_+(u))=\lambda_5(\Omega)$.
All inequalities in the positive-sign chain are then equalities.
From $\mathcal R(u^+)=\lambda_4(\Omega)$ we obtain
$Q(u^-)=Q(u^+)=Q(u)=0$. The spectral decomposition on $S$ yields
$-\Delta u=\lambda_4(\Omega)u$ in $\Omega$.
Every positive nodal domain $D_j$ therefore has
$\lambda_1(D_j)=\lambda_4(\Omega)$, and $u|_{D_j}$ is a first
eigenfunction. Combining this with
$\lambda_2(D_{+}(u))=C_N\lambda_4(\Omega)>\lambda_4(\Omega)$
shows that $D_+(u)$ is connected.
Equality in PPW, Proposition~\ref{prop:ppw-equality}, and
Lemma~\ref{lem:ball} then give
$\lambda_{2N+2}(\Omega)<C_N\lambda_4(\Omega)$. Since $N\ge2$,
\[
 \lambda_5(\Omega)\le\lambda_{2N+2}(\Omega)
 <C_N\lambda_4(\Omega)=\lambda_5(\Omega),
\]
a contradiction. The same argument applies to the negative sign.
\end{proof}

\begin{lemma}\label{lem:neighborhood}
There is a neighborhood $\mathcal O$ of $K$ in $\mathcal S(S)$
such that, for every $u\in\mathcal O$, both sign parts are nonzero,
$\bform[u^+]<0$, $\bform[u^-]<0$, and
\[
 \indminus\bigl(\bform|_{H_0^1(D_+(u))}\bigr)
 =\indminus\bigl(\bform|_{H_0^1(D_-(u))}\bigr)=2.
\]
\end{lemma}

\begin{proof}
Fix $u_0\in K$. By Lemma~\ref{lem:strict},
$\lambda_2(D_\pm(u_0))<\lambda_5(\Omega)$. Hence $\bform$ is
negative definite on the two-dimensional span of the first two
orthonormal Dirichlet eigenfunctions of each sign set.
Approximate the first two orthonormal eigenfunctions on each sign
set by two compactly supported smooth functions so closely that
their span remains a two-dimensional negative subspace.
The union of their supports in either sign set is compact.
On it $u_0$ has a positive lower bound or a negative upper bound.
As $u\to u_0$ in the finite-dimensional space $S$, convergence is
uniform on this compact set. Thus the same test functions belong
to $C_c^\infty(D_\pm(u))$ for all nearby $u$ and still give index
at least two. Since the sign sets are disjoint and the total
negative index is four, both local indices equal two.

The proof of Lemma~\ref{lem:strict} gives $u_0^\pm\ne0$ and
$\mathcal R(u_0^\pm)\le\lambda_4(\Omega)$. Thus
\[
 \bform[u_0^\pm]
 \le\bigl(\lambda_4(\Omega)-\lambda_5(\Omega)\bigr)\norm{u_0^\pm}_2^2<0.
\]
By continuity of the truncation maps in $H^1$, we may shrink the
neighborhood of $u_0$ so that $\bform[u^\pm]<0$ throughout it.
In particular, both sign parts are nonzero there.

The set $K$ is closed in the compact sphere $\mathcal S(S)$.
Choose the preceding neighborhoods at every point of $K$ and take
a finite subcover. Their union is the required $\mathcal O$.
\end{proof}

We now replace the continuous zero set $K=F^{-1}(0)$ by a smooth
separating surface suitable for degree theory. The approximation must
be close enough to keep its zero set inside the neighborhood where
the negative-index conclusions hold, while preserving opposite signs
at $e_1$ and $-e_1$. The following lemma produces such a regular
level set.
\begin{lemma}\label{lem:smoothing}
For every $\varepsilon>0$ there is a smooth function
$h:\mathcal S(S)\to\R$ such that
\[
 \norm{h-F}_{C^0}<\varepsilon,\qquad
 h(e_1)<0<h(-e_1),\qquad h^{-1}(0)\subset\mathcal O,
\]
and $0$ is a regular value of $h$.
\end{lemma}

\begin{proof}
The compact set $\mathcal S(S)\setminus\mathcal O$ is disjoint
from $K$, so $|F|$ attains a positive minimum $\delta$ on it.
Let $\mu=\min\{-F(e_1),F(-e_1)\}$ and choose
$0<\gamma<\tfrac12\min\{\varepsilon,\delta,\mu\}$.
Smooth functions are uniformly dense in the continuous functions
on the compact smooth manifold $\mathcal S(S)$. Thus choose a
smooth $g$ with $\norm{g-F}_{C^0}<\gamma$. Sard's theorem gives a
regular value $c\in(-\gamma,\gamma)$ of $g$. Put $h=g-c$.
For smooth approximation and Sard's theorem see
\cite[Theorems~6.21 and~6.10, respectively]{Lee2012}.

The value $0$ is regular for $h$, and
\begin{align*}
 & \norm{h-F}_{C^0}\le\norm{g-F}_{C^0}+|c|<2\gamma<\varepsilon,\\
 & h(e_1)=F(e_1)+(g(e_1)-F(e_1))-c
 \le F(e_1)+2\gamma<F(e_1)+\mu\le0,\\
 & h(-e_1)=F(-e_1)+(g(-e_1)-F(-e_1))-c
 \ge F(-e_1)-2\gamma>F(-e_1)-\mu\ge0.
\end{align*}
For $x\in\mathcal S(S)\setminus\mathcal O$,
$|F(x)-h(x)|<2\gamma<\delta$, so $h(x)\ne0$. This proves
$h^{-1}(0)\subset\mathcal O$.
\end{proof}

Fix a function $h$ supplied by Lemma~\ref{lem:smoothing}
and set $M=h^{-1}(0)$.
Since $M$ avoids $e_1$ and $-e_1$, define
\[
 \xi(u)=\frac{u-\ip u{e_1}e_1}{\sqrt{1-\ip u{e_1}^2}}
 \in\mathcal S(e_1^\perp\cap S)\cong\Sphere^2.
\]

\begin{proposition}\label{prop:degree-one}
With its boundary orientation as below, the total degree of
$\xi:M\to\Sphere^2$ satisfies $\deg\xi=\pm1$.
\end{proposition}

\begin{proof}
Define
\[
 W=\{u\in\mathcal{S}(S):h(u)\le0\}.
\]
Then $e_1\in W$ and $-e_1\notin W$.
Since $0$ is a regular value, $W$ is a compact three-dimensional
manifold with boundary $M$. As a three-dimensional submanifold of
the oriented manifold $\mathcal S(S)$, it is orientable. Choose
an orientation and give $M$ the boundary orientation.
Choose $\varepsilon>0$ so small that the open geodesic ball
$B_\varepsilon(e_1)$ has closure contained in $\{h<0\}$, and put
\[
 W_\varepsilon=W\setminus B_\varepsilon(e_1),\qquad
 \partial W_\varepsilon=M\sqcup\partial B_\varepsilon(e_1).
\]
This set avoids $e_1$ and $-e_1$, so $\xi$ is smooth on it.

Let $\sigma$ be the standard area form on
$\mathcal S(e_1^\perp\cap S)$. Since $d\sigma=0$, also
$d(\xi^*\sigma)=0$. Stokes' theorem
\cite[Theorem~16.11]{Lee2012} yields
\[
 \int_M\xi^*\sigma\ \pm\int_{\partial B_\varepsilon(e_1)}\xi^*\sigma
 =\int_{\partial W_\varepsilon}\xi^*\sigma
 =\int_{W_\varepsilon}d(\xi^*\sigma)=0.
\]
Parametrize the small geodesic sphere by $\rho_\varepsilon(v)=\cos\varepsilon\,e_1+\sin\varepsilon\,v,
 \  v\in\mathcal S(e_1^\perp\cap S).$ 
It has norm one and inner product $\cos\varepsilon$ with $e_1$,
so it lies on $\partial B_\varepsilon(e_1)$, and
\[
 \xi(\rho_\varepsilon(v))
 =\frac{\cos\varepsilon\,e_1+\sin\varepsilon\,v
                -\cos\varepsilon\,e_1}{\sqrt{1-\cos^2\varepsilon}}=v.
\]
Consequently $ \int_{\partial B_\varepsilon(e_1)}\xi^*\sigma
 =\pm\int_{\mathcal S(e_1^\perp\cap S)}\sigma=\pm4\pi.$ 
It follows that $\int_M\xi^*\sigma=\pm4\pi$. By the integral
formula for degree \cite[Theorem~17.35]{Lee2012}, $\int_M\xi^*\sigma
 =\deg(\xi)\int_{\mathcal S(e_1^\perp\cap S)}\sigma,$ 
and hence $\deg\xi=\pm1$.
\end{proof}

\subsection*{Completion of the proof of Theorem~\ref{thm:main}}

Let $P:H_0^1(\Omega)\to S$ be the $L^2$-orthogonal projection.
Since $\bform$ is nonnegative on $S^\perp\cap H_0^1(\Omega)$,
$P$ is injective on every $\bform$-negative subspace.
For $u\in M$, define $ \mathcal{N}(u)=\{v\in H_0^1(D_+(u)):\bform(v,u^+)=0\}.$ 
Lemma~\ref{lem:neighborhood} gives $\bform[u^+]<0$, and therefore
the $\bform$-orthogonal direct sum $ H_0^1(D_+(u))=\spanof\{u^+\}\oplus \mathcal{N}(u).$ 
The sign space has negative index two, so $\mathcal{N}(u)$ has negative
index one and Lemma~\ref{lem:cone} applies.

Fix $u_0\in M$ and choose $z_0\in \mathcal{N}(u_0)$ with $\bform[z_0]<0$.
Approximate it in $H^1$ by
$\eta\in C_c^\infty(D_+(u_0))$, and set
\[
 \varphi_{u_0}(u)=\eta-
       \frac{\bform(\eta,u^+)}{\bform[u^+]}u^+.
\]
For a sufficiently close approximation, $|\bform(\eta,u_0^+)|$
is sufficiently small that $\varphi_{u_0}(u_0)$ is negative.
Convergence $u\to u_0$ is uniform on $\operatorname{supp}\eta$;
thus, for nearby $u$, the support stays in $D_+(u)$.
Shrinking the neighborhood also gives
$\bform[\varphi_{u_0}(u)]<0$. Since
$\bform(\varphi_{u_0}(u),u^+)=0$, this vector lies in $\mathcal{N}(u)$.
The denominator remains nonzero, and truncation is continuous in
$H^1$, so $\varphi_{u_0}$ is $H^1$-continuous on that neighborhood.

Compactness of $M$ gives a finite open cover $\{U_j\}$ with
corresponding local choices $\varphi_j$. On overlaps define $
 s_{jk}(u)=-\operatorname{sgn}\bform(\varphi_j(u),\varphi_k(u)).$ 
By Lemma~\ref{lem:cone}, $s_{jk}$ takes values in $\{-1,1\}$;
the value $1$ means that the two vectors lie in the same negative
cone, and $-1$ means that they lie in opposite cones. Hence
$s_{jk}s_{kl}=s_{jl}$. Gluing
$\bigsqcup_j(U_j\times\{-1,1\})$ by
\[
 (u,\sigma)_j\sim(u,s_{jk}(u)\sigma)_k
\]
defines a double cover $p:\widehat M\to M$; see
\cite[Section~1.3]{Hatcher2002} for covering spaces.
Choose a partition of unity $\{\rho_j\}$ subordinate to the cover
\cite[Theorem~2.23]{Lee2012}. For $\widehat u\in\widehat M$, put
\[
 \varphi(\widehat u)
 =\sum_j\rho_j(u)\sigma_j(\widehat u)\varphi_j(u),
 \qquad u=p(\widehat u).
\]
This is continuous. At a fixed $\widehat u$, all vectors with
nonzero coefficient belong to the same convex negative cone of
$\mathcal{N}(u)$. Thus
\begin{equation}\label{eq:source-selection}
 \varphi(\widehat u)\in H_0^1(D_+(u)),\qquad
 \bform(\varphi(\widehat u),u^+)=0,\qquad
 \bform[\varphi(\widehat u)]<0.
\end{equation}

Fix $\widehat u$ and abbreviate
$u=p(\widehat u)$,
$\varphi=\varphi(\widehat u)$.
By~\eqref{eq:source-selection} and orthogonality
of the sign spaces,
$u^+,u^-,\varphi$ are pairwise
$\bform$-orthogonal negative vectors.
 They span a three-dimensional negative subspace
$V$, and $P$ is injective on $V$. Define $ L(u)=P\spanof\{u^+,u^-\}.$ 
Then $P\varphi\notin L(u)$. Since $Pe_1=e_1$,
\begin{align*}
 \ip{P|u|-\ip{|u|}u u}{e_1}
 &=\ip{u^+}{e_1}+\ip{u^-}{e_1}-\ip{|u|}u\ip u{e_1}\\
 &=(1-\norm{u^+}_2^2+\norm{u^-}_2^2)\ip{u^+}{e_1} +(1+\norm{u^+}_2^2-\norm{u^-}_2^2)\ip{u^-}{e_1}\\
 &=2\norm{u^-}_2^2\ip{u^+}{e_1}
       +2\norm{u^+}_2^2\ip{u^-}{e_1}.
\end{align*}
Because $e_1>0$ and both sign parts are nonzero, this quantity is
strictly positive. Denote it by $\beta$, and define
\[
 x=P\varphi-\ip{P\varphi}u u,\qquad
 w=x-\frac{\ip x{e_1}}{\beta}\bigl(P|u|-\ip{|u|}u u\bigr).
\]
Since $\norm u_2=1$ and $Pu=u$, both $x$ and
$P|u|-\ip{|u|}u u$ are perpendicular to $u$, hence $w\perp u$.
The definition of $\beta$ also gives $w\perp e_1$. Moreover, $P\varphi\notin L(u)=P\spanof\{u^+,u^-\}
                      =P\spanof\{|u|,u\}$ 
forces $w\ne0$. We have therefore obtained a nowhere zero
continuous map
\[
 T:\widehat M\longrightarrow e_1^\perp\cap S\cong\R^3,
 \qquad T(\widehat u)=w.
\]
Set $\Gamma=\xi\circ p:\widehat M\to\mathcal S(e_1^\perp\cap S)$.
Then $w\perp u,e_1$ gives
\[
 \ip{T(\widehat u)}{\Gamma(\widehat u)}
 =\left\langle w,
   \frac{u-\ip u{e_1}e_1}{\sqrt{1-\ip u{e_1}^2}}\right\rangle=0.
\]
The covering surface $\widehat M$ is compact and has no boundary.
Give it the orientation pulled back from $M$ by $p$.

Lemma~\ref{lem:degree-zero} gives
$\deg\Gamma=0$.
On the other hand, Proposition~\ref{prop:degree-one}
and the fact that $p$ is an orientation-preserving
two-sheeted cover give $\deg\Gamma=2\deg\xi=\pm2$,
a contradiction.
 This completes the proof of
$\lambda_5(\Omega)<C_N\lambda_4(\Omega)$,
and hence of Theorem~\ref{thm:main}.\qed

\section{Disconnected cases and sharpness}\label{sec:sharpness}

\begin{corollary}\label{cor:equality}
For every nonempty bounded open set $G\subset\R^N$, $N\ge2$,
\[
 \lambda_5(G)\le C_N\lambda_4(G).
\]
Equality holds if and only if $G$ has four distinct connected
components $G_1,G_2,G_3,G_4$ and four congruent balls $B_1,B_2,B_3,B_4$
such that $H_0^1(G_i)=H_0^1(B_i)$ for $1\le i\le4$, while every
remaining component $G'$ satisfies $\lambda_1(G')\ge\lambda_2(B_1)$.
\end{corollary}

\begin{proof}
The Dirichlet spectrum of a bounded open set is the union, with
multiplicity, of the spectra of its connected components.
Compactness of $H_0^1(G)\hookrightarrow L^2(G)$ implies that only
finitely many eigenvalues lie below any fixed threshold.
Suppose first that $\lambda_5(G)\ge C_N\lambda_4(G)$.
There are exactly four eigenvalues strictly below $C_N\lambda_4(G)$,
and they are all at most $\lambda_4(G)$. Suppose these arise from
components $G_1,\ldots,G_r$, and let $k_i$ be the number contributed
by $G_i$ below that threshold. Then
\[
 k_i\ge1,\qquad \sum_{i=1}^rk_i=4,\qquad
 \lambda_{k_i}(G_i)\le\lambda_4(G),\qquad
 \lambda_{k_i+1}(G_i)\ge C_N\lambda_4(G).
\]
If $k_i=2$ or $3$, Lemma~\ref{lem:four-second} gives $
 \lambda_{k_i+1}(G_i)\le\lambda_4(G_i)
 <C_N\lambda_2(G_i)\le C_N\lambda_{k_i}(G_i)
 \le C_N\lambda_4(G),$ 
a contradiction. If $k_i=4$, Theorem~\ref{thm:main} gives $\lambda_5(G_i)<C_N\lambda_4(G_i)=C_N\lambda_4(G),$ 
again a contradiction. Hence $r=4$ and $k_1=k_2=k_3=k_4=1$.

For $1\le i\le4$, PPW gives
\[
 C_N\lambda_4(G)\le\lambda_2(G_i)
 \le C_N\lambda_1(G_i)\le C_N\lambda_4(G).
\]
All are equalities, so $\lambda_1(G_i)=\lambda_4(G)$ and
$\lambda_2(G_i)=C_N\lambda_4(G)$. Thus
$\lambda_5(G)=C_N\lambda_4(G)$; a strict violation is impossible.

In the equality case, Proposition~\ref{prop:ppw-equality} gives,
for each $i$, a ball $B_i$ whose positive normalized ground state
agrees almost everywhere with that of $G_i$ after zero extension.
Lemma~\ref{lem:form-ball} yields $H_0^1(B_i)=H_0^1(G_i)$, so $ \lambda_1(B_i)=\lambda_1(G_i)=\lambda_1(G).$ 
The balls have the same radius and are congruent. No other
component has an eigenvalue strictly below
$C_N\lambda_4(G)=\lambda_2(B_1)$, so
$\lambda_1(G')\ge\lambda_2(B_1)$.

Conversely, if the specified components exist, then
\[
 \lambda_1(G)=\lambda_2(G)=\lambda_3(G)=\lambda_4(G)=\lambda_1(G_1),
\]
and
\[
 \lambda_5(G)=\lambda_2(B_1)=C_N\lambda_1(B_1)=C_N\lambda_4(G).
\]
This proves the corollary.
\end{proof}

\begin{corollary}\label{cor:sharpness}
For every $N\ge2$,
\[
 \sup_{\substack{\Omega\subset\R^N\ \mathrm{bounded\ domain}\\
                         \partial\Omega\ \mathrm{smooth}}}
 \frac{\lambda_5(\Omega)}{\lambda_4(\Omega)}=C_N.
\]
\end{corollary}

\begin{proof}
Let $U$ be the union of four congruent balls with disjoint closures.
Join them by tubes of shrinking radius and smooth the junctions
outwards. This gives smooth bounded connected domains
$\Omega_\varepsilon\supset U$, all contained in a fixed ball $B_0$,
with $|\Omega_\varepsilon\setminus U|\to0$. We include the
variational convergence argument; compare \cite[Section~4]{Daners2003}.

Domain monotonicity gives
$\lambda_j(\Omega_\varepsilon)\le\lambda_j(U)$. For fixed $j$,
zero-extend the first $j$ orthonormal eigenfunctions to $B_0$.
They are bounded in $H_0^1(B_0)$. After taking a subsequence,
they converge weakly in $H^1$ and strongly in $L^2$ to orthonormal
limits. If $f_\varepsilon\to f$ is one such convergence, then
\[
 \int_{B_0\setminus U}|f|^2
 =\int_{B_0\backslash \Omega_{\varepsilon}}|f-f_{\varepsilon}|^2+\int_{\Omega_{\varepsilon}\backslash U}|f|^2
 \le\norm{f-f_\varepsilon}_{2,B_0}^2
       +\int_{\Omega_\varepsilon\setminus U}|f|^2\longrightarrow0.
\]
The last term tends to zero by absolute continuity of the integral.
Since $U$ is a finite union of smooth balls, the zero-extension
characterization places each limit in $H_0^1(U)$.
Choose a subsequence realizing the lower limit of the $j$th
eigenvalue. Weak lower semicontinuity, applied to every linear
combination of the first $j$ eigenfunctions, and min--max give the
reverse inequality. Hence
$\lambda_j(\Omega_\varepsilon)\to\lambda_j(U)$.
Finally $\lambda_4(U)=\lambda_1(B_1)$ and
$\lambda_5(U)=\lambda_2(B_1)$; the upper bound follows from
Theorem~\ref{thm:main}.
\end{proof}

\section*{Acknowledgements}

The author thanks Quanyu Tang for his help with the Lean formalization.

\end{document}